\documentclass[reqno,12pt]{article}
\usepackage{amssymb,latexsym}
\usepackage{amsmath, enumerate, amsfonts, amsthm}
\usepackage{color}
\usepackage{txfonts}
\usepackage{mathrsfs}
\usepackage{indentfirst}
\usepackage[margin=3cm]{geometry}
\newtheorem{theorem}{Theorem}[section]
\newtheorem{corollary}[theorem]{Corollary}  %the tag of corollary is the same to {theorem}
\newtheorem{lemma}[theorem]{Lemma}
\newtheorem{definition}[theorem]{Definition}
\newtheorem{proposition}[theorem]{Proposition}
\newtheorem{remark}[theorem]{Remark}
\newtheorem{example}[theorem]{Example}
\newtheorem{conjecture}[theorem]{Conjecture}
\newtheorem{theoremalph}{Theorem}

\newcommand{\bta}{\begin{theoremalph}}
\newcommand{\eeta}{\end{theoremalph}}
\newcommand{\bth}{\begin{theorem}}
\newcommand{\eeth}{\end{theorem}}
\newcommand{\ble}{\begin{lemma}}
\newcommand{\ele}{\end{lemma}}
\newcommand{\bco}{\begin{corollary}}
\newcommand{\eco}{\end{corollary}}
\newcommand{\bde}{\begin{definition}}
\newcommand{\ede}{\end{definition}}
\newcommand{\bpr}{\begin{proposition}}
\newcommand{\epr}{\end{proposition}}
\newcommand{\bre}{\begin{remark}}
\newcommand{\ere}{\end{remark}}
\newcommand{\beg}{\begin{example}}
\newcommand{\eeg}{\end{example}}
\newcommand{\bej}{\begin{conjecture}}
\newcommand{\eej}{\end{conjecture}}

\newcommand{\beq}{\begin{equation}}
\newcommand{\eeq}{\end{equation}}
\newcommand{\ben}{\begin{equation*}}
\newcommand{\een}{\end{equation*}}
\newcommand{\beqn}{\begin{eqnarray}}
\newcommand{\eeqn}{\end{eqnarray}}
\newcommand{\be}{\begin{eqnarray*}}
\newcommand{\ee}{\end{eqnarray*}}
\newcommand{\ban}{\begin{align*}}
\newcommand{\ean}{\end{align*}}
\newcommand{\bal}{\begin{align}}
\newcommand{\eal}{\end{align}}

\newcommand{\wi}{\widetilde}
\newcommand{\ol}{\overline}

\begin{document}
\title{\large\bf On the Avez-Kaimanovich-Vershik entropy and rigidity theorems for the Witten Laplacian on complete Riemannian manifolds}
\author{Siqi Jian \ \ Xiang-Dong Li\thanks{
Research of X.-D. Li has been supported by National Key R\&D Program of China (No. 2020YF0712700),  NSFC No. 12571159,  12171458,  11771430 and Key Laboratory RCSDS, CAS, No. 2008DP173182.
} \ \ Yu-Zhao Wang\thanks{Research of Y.-Z. Wang has been supported  by NSFC No. 11626152 and 11701347.}}
\date{}
\maketitle

\begin{center}
{\small\it The second author would like to dedicate this paper to the memory of Professor Nessim Sibony, who encouraged him to study the topic of this paper.}
\end{center}

\begin{abstract}
We study the Avez--Kaimanovich--Vershik entropy for the Witten Laplacian
on regular covers of compact weighted Riemannian manifolds. We prove a
Martin-boundary formula for this entropy and derive geometric rigidity
under a Bakry--\'Emery curvature-dimension bound. The weighted warped
splitting also gives a skew-product representation of the diffusion.

\vspace{5mm}
\vspace{5mm}

Bakry-\'Emery Ricci curvature, gradient estimate.
\end{abstract}

\tableofcontents

\section{Introduction}
The Avez-Kaimanovich-Vershik entropy detects triviality of the Poisson
boundary, which represents bounded harmonic functions. We first recall the
background of this entropy.
In \cite{AV72}, Avez introduced the asymptotic entropy in the ergodic theory of random walks on 
groups.  Let $G$ be an infinite, countable, discrete group with identity
element $e$, and let $\mu$ be a probability measure on $G$ whose support generates $G$ as a semigroup.
Let $\{X_i(\omega), i\geq 1\}$ be
independent, identically distributed $G$-valued random variables with law $\mu$. The random walk on $G$ is defined by
$$S_n(\omega)=X_1(\omega)X_2(\omega)\cdot\cdot\cdot X_n(\omega), \ \ \ n\in \mathbb{N}.$$
For each $n\in \mathbb{N}$, $X_n$ can be viewed as the coordinate projection of the infinite
product probability space
$(\Omega,\mathbb{P})=(G^{\mathbb{N}_+},\mu^{\mathbb{N}_+})$ onto $(G, \mu)$, where $\mathbb{N}_+$ is the set of positive integers.
By Kingman's subadditive ergodic theorem, if the Shannon information entropy of $\mu$ is finite, i.e., 
$$H(\mu):=-\sum_{x\in G}\mu(x)\log\mu(x)<+\infty,$$ then the asymptotic entropy $h=h(G,\mu)$ for the $(G,\mu)$ can be defined as follows \cite{AV72}:
\begin{equation*}
h:=\lim_{n\rightarrow \infty}-{1\over n}\log\mu^{\ast
n}(S_n(\omega))=\lim_{n\rightarrow \infty}{1\over n}H(\mu^{\ast n})\quad a.e.\;\omega\in\Omega.
\end{equation*}
Here $\mu^{\ast n}$  denotes the $n$-th convolution power of $\mu$, which is the law of $S_n$. 

In \cite{AV74}, Avez proved that, whenever $h(\mu)= 0$, then $\mu$ satisfies
the Liouville property: bounded $\mu$-harmonic functions are constant. 
In \cite{KV83}, Kaimanovich and Vershik proved its converse. See also an 
independent work of Derriennic \cite{Der}. Therefore, 
when the Shannon information entropy of the
transition probability for the random walk on the group $G$ is finite, then the asymptotic entropy
$h(\mu)$ equals $0$ if and only if the group $G$ together with $\mu$ has the Liouville property, i.e. any
bounded harmonic function on $G$ is constant.  
 In the language of 
potential theory, the Liouville property is equivalent to the triviality of the shift-invariant $\sigma$-field of the random walk (its Poisson boundary), see \cite{Der, KV83, Woess}.

  In \cite{Kai86}, Kaimanovich extended the notion of
the asymptotic entropy $h$ to Brownian motions on the regular
cover $\widetilde{M}$ of a compact Riemannian manifold, and proved
that the asymptotic entropy $h$ for Brownian motions on
$\widetilde{M}$ equals $0$ if and only if the manifold $\widetilde{M}$ has the
Liouville property, i.e. every bounded harmonic function on
$\widetilde{M}$ is constant. He also proved fundamental
relationships between the asymptotic entropy $h$, the linear drift $\ell$, the volume entropy $v$, and the
bottom $\lambda_0$ of the spectrum of the nonnegative Laplace-Beltrami operator. See Section 2 below. In this paper, we call $h$ the Avez-Kaimanovich-Vershik (AKV) entropy.

In \cite{Led96, Led10, LS14, LW10}, Ledrappier and his
collaborators further developed the study of the Avez-Kaimanovich-Vershik entropy theory with 
its applications in the setting of Riemannian manifolds.
In \cite{Led10}, Ledrappier proved that on a regular Riemannian cover 
of a compact Riemannian
manifold, the linear drift $\ell$ and the Kaimanovich entropy $h$ are
geometric invariants defined by asymptotic properties of the Brownian motion. Moreover, he proved  
that $\ell^2\leq h$.  In \cite{LW10}, Ledrappier and Wang  extended the theory of the Patterson-Sullivan
measure to regular covers of compact manifolds without a negative curvature assumption.
%More generally, let  $\widetilde{M}\rightarrow M$ be a regular Riemannian covering of
%a compact manifold $M$ and $G$ the discrete group of deck transformations.
%We will consider the Busemann compactification of $\widetilde{M}$, denoted
%by $\widehat{M}$. On the Busemann boundary $\partial\widehat{M}$  we will construct a Patterson-
%Sullivan measure which retains the essential features of the classical
%theory. 
Moreover, they proved a 
rigidity theorem for the volume entropy, which says that for a closed manifold 
with Ricci curvature bounded from below, if the
universal cover has maximal volume entropy, then it is isometric to real hyperbolic space with the corresponding curvature. For  a 
short proof to the rigidity of volume entropy of Ledrappier and Wang, see \cite{Liu}. 
In \cite{Gu80, Kai86, Kai98, Led96}, the so-called fundamental inequality was 
proved,  which says that for Brownian motion on a regular cover of a compact Riemannian manifold, 
the AKV entropy $h$, the linear drift $\ell$, the bottom $\lambda_0$ of the
$L^2$ spectrum of $-\Delta$ and the volume entropy $v$ satisfy
\begin{eqnarray}
4\lambda_0\leq h\leq \ell v\leq v^2.
\end{eqnarray}

In \cite{Math15}, Mathieu showed that the asymptotic entropy of a random 
walk on a nonelementary
hyperbolic group with symmetric and bounded increments is differentiable
and  he identified its derivative as a correlation. He also proved similar
results for the linear drift (i.e., the rate of escape) of random walk. 
In \cite{LP21}, Lyons and Peres gave a positive answer to a question of Kaimanovich 
and Vershik from 1979, showing that
the final configuration of lamps for simple random walk on the lamplighter group over 
$\mathbb{Z}^d$ ($d\geq 3$)
is the Poisson boundary. For $d\geq 5$, this had been shown earlier by Erschler \cite{Er11}.

The AKV entropy has been also used as an important tool to prove some rigidity theorems in geometric analysis on Riemannian manifolds and K\"ahler manifolds. Combining geometric analysis and the AKV entropy theory, X. D. Wang \cite{Wa08} proved
that if $\widetilde{M}$ is the universal cover of an $n$-dimensional compact
Riemannian manifold $(M,g)$ with the Ricci curvature $Ric\geq
-(n-1)$, then the entropy $h(\widetilde{M})\leq (n-1)^2$ and the equality
holds if and only if $\widetilde{M}$ is isometric to the hyperbolic space
$\mathbb{H}^{n}$.  
O. Munteanu \cite{Mu} obtained a corresponding characterization for
compact K\"ahler manifolds.
The upper bound $\lambda_0(\widetilde{M})\leq {(n-1)^2\over 4}$ and
the characterization of equality are also discussed in \cite{Wa08}.
For an upper bound in the weighted setting, see \cite{WLF}.

The purpose of this paper is to extend the above-mentioned results for the usual Laplace-Beltrami operator to the
weighted Laplace-Beltrami operator (called the Witten Laplacian in this paper) on complete Riemannian manifolds with weighted volume measure. We prove estimates and the fundamental inequality for the AKV entropy, the linear drift and the volume entropy of the $L$-diffusion process under a Bakry-\'Emery curvature-dimension condition. Combining geometric analysis and the AKV entropy theory, we prove rigidity theorems in this setting. Our results extend the work of Ledrappier \cite{Led10}, Li and Wang \cite{LW}, Ledrappier and Wang \cite{LW10}, and Wang \cite{Wa08}, and give a probabilistic application to the skew-product representation of diffusions on Riemannian manifolds.

The proof of the Martin-boundary formula for the Witten Laplacian
identifies the limit of the increments of the mean heat-kernel entropy
with an averaged relative entropy on the boundary. It uses the
conservative weighted heat flow and stationarity on the compact quotient.

In Section 2, we introduce the notation and state the main results.
Section 3 establishes the entropy and drift estimates. Section 4 proves
the rigidity theorems, including the Martin-boundary formula. Section 5
gives the probabilistic consequence of the splitting.
In a forthcoming paper by the second named author, we will extend our main results to $\mathrm{RCD}$ spaces.

\medskip

\noindent{\bf Acknowledgement}. The second named author would like to express his deep memory  to Professor Nessim Sibony, who encouraged him to study
the asymptotic entropy and Martin boundary theory during a conference held in Orsay in June 2010. He would like to thank Prof. V. A. Kaimanovich and Prof. A. Vershik for helpful discussions in the early stages of this work.  The second named author has reported the main results of this paper in an International Conference on Stochastic Analysis held in Tohoku University at Sendai in September 2015, and in some seminar talks in  Chengdu, Fuzhou and Shanghai during the past years. He would like to thank Professor K. Kuwae and other colleagues for their invitations and interests on this work.
  
  \section{Notations and main results}
  
Let us first introduce some notation (see \cite{Li05} for details). Let $(M^n,g)$ be a connected, closed $n$-dimensional Riemannian manifold, $\widetilde{M}$ a regular cover of $M$ with covering map $\pi: \widetilde{M} \rightarrow M$, and $M\cong G \backslash \widetilde{M}$, where $G$ is a discrete group of
isometries of $\widetilde{M}$ acting freely. We denote by $\widetilde{M}_0$
the fundamental domain, $d_{\widetilde{M}}$, $d_M$ the respective distance
functions on $\widetilde{M}$ and $M$, $\Delta$ the Laplace-Beltrami
operator, and $\mathrm{vol}_g$ the Riemannian volume measure, i.e.,
$d\mathrm{vol}_g(x)=\sqrt{\det g(x)}\,dx$.
Let $\phi \in C^2(\widetilde{M})$ be $G$-invariant, that is,
$\phi(x)=\phi(gx)$ for all $x\in \widetilde{M}$ and $g\in G$.
Thus $\phi$ also defines a function on $M$. Denote by $\mu$ the
weighted volume measure on $\widetilde{M}$, normalized on a fundamental domain, given by
$d\mu(x)=\frac{e^{-\phi(x)}\,d\mathrm{vol}_g(x)}{\int_M e^{-\phi(z)}\,d\mathrm{vol}_g(z)}.$
Then the Witten Laplacian
$$L:=\Delta-\nabla\phi\cdot\nabla$$
has a self-adjoint realization on $L^2(\widetilde{M},\mu)$, 
and satisfies
the following integration by parts formula
\begin{equation*}
\int_{\widetilde{M}}\langle\nabla u, \nabla v\rangle
d\mu=-\int_{\widetilde{M}} (Lu) vd\mu=-\int_{\widetilde{M}} (Lv)
 ud\mu,\ \ \ \forall u,v\in C_0^{\infty}(\widetilde{M}).
\end{equation*}
The $m$-dimensional Bakry-\'Emery Ricci
curvature associated with the Witten Laplacian $L$ is defined by
\begin{equation*}
Ric_{m,n}(L):= Ric + \nabla^2\phi-{\nabla \phi\otimes \nabla \phi
\over m-n},\quad m>n.
\end{equation*}
When $m=n$, we take $\phi$ constant and set $Ric_{n,n}(L)=Ric$.
The notation $Ric_{m,n}(L)\geq-K$ means $Ric_{m,n}(L)\geq-Kg$.
Since $M$ is compact, we can always choose an integer $m>n$ and a constant
$K\geq 0$ such that
\begin{equation}\label{Eq22}
 Ric_{m,n}(L)\geq -K.
\end{equation}

By It\^o's SDE theory, there exists a minimal diffusion process
$\{\widetilde{X}_t, t\geq 0\}$ on $\widetilde{M}$ whose infinitesimal generator is $L$.
It is conservative since $\widetilde{M}$ is a regular cover of the compact
manifold $M$ (see \cite[p.~1315]{Li05}). Let
$\{\mathbb{\widetilde{P}}_x,\ x\in \widetilde{M}\}$,
$\{\mathbb{\widetilde{E}}_x,\ x\in \widetilde{M}\}$ and
$\{\widetilde{P}_t(x,y): t>0,\ x,y \in\widetilde{M}\}$ be the Markov family,
the expectation operators and the heat kernel with respect to the lifted weighted measure, respectively.
The projection of $\{\widetilde X_t\}$ under $\pi$ is the diffusion
$\{X_t\}$ on $M$. A trajectory of $\{X_t\}$ has a unique lift once its
starting point in $\widetilde M$ has been fixed. To simplify the notation, we use $d\mu$ for both the weighted probability measure on $M$ and its natural lift to $\widetilde M$. In particular, $\pi_\sharp(\mu|_{\widetilde M_0})=\mu$ on $M$ and $\mu(\widetilde M_0)=1$.

Let $\widetilde{L}$ and $L$ be the infinitesimal generators of $\{\widetilde{X}_t, t\geq 0\}$ and  
$\{X_t, t\geq 0\}$ respectively. We have 
\begin{eqnarray*}
\widetilde{L}(f\circ \pi)=(Lf)\circ \pi, \ \ \forall f\in C^\infty(M).
\end{eqnarray*}
Thus, $\{\widetilde{X}_t, t\geq 0\}$ and  
$\{X_t, t\geq 0\}$  have the same infinitesimal generator $L$ restricted on
$M$. Let $\{\mathbb{P}_x,\ x\in M\},$ $\{\mathbb{E}_x,\ x\in M\}$
and $\{P_t(x,y): t>0,\ x,y \in M\}$ be the Markov family,
 the expectation operators and
 the heat kernel with respect to the weighted probability measure, respectively. The heat kernel has
the following relation:
\begin{equation}\label{ghk}
P_t(x,y)=\sum_{g\in G}\widetilde{P}_t(\widetilde{x},g\widetilde{y}),
\end{equation}
where the lifts of $x$, $y$ in $M$ are $\widetilde{x}$,
$\widetilde{y}$ in $\widetilde{M}$.
Let the spaces of trajectories $C(\mathbb{R}_+,\widetilde{M})$,
$C(\mathbb{R}_+,M)$ be the continuous maps from $\mathbb{R}_+$ to
respectively $\widetilde{M}$ and $M$ with the natural projection
induced by $\pi$. The shift operators $\{\sigma_s, s\geq0\}$ are
self maps on $C(\mathbb{R}_+,M)$ such that
\begin{equation*}
\sigma_s \omega(t)=\omega(t+s),\ \ \omega \in C(\mathbb{R}_+,M).
\end{equation*}
The measure $\mu$ on $M$ is the unique invariant probability measure for $\{X_t,
t\geq 0\}$.
\begin{proposition}\label{Prop11}
The measure $$\mathbb{P}_{\mu}:=\int_M \mathbb{P}_x d\mu(x)$$ on
$C(\mathbb{R}_+,M)$ is ergodic under the shifts $\sigma_s$.
\end{proposition}

Following  Kaimanovich \cite{Kai86} and
Ledrappier \cite{Led96}, we introduce four fundamental quantities: the entropy profile $h(s)$, the linear drift $\ell$, weighted volume entropy $v$ and the bottom of the $L^2$ spectrum $\lambda_0$ of $-\widetilde{L}$ on the regular covers of a compact Riemannian manifold.

The entropy profile $h(s)$ is the exponential decay rate of the heat kernel
along the diffusion sample paths at time scale $s>0$. In particular, $h=h(1)$ is called the Kaimanovich entropy. The linear drift $\ell$ is the asymptotic velocity of the diffusion sample paths, and the volume entropy $v$ is the exponential growth rate of the weighted volume. More precisely,
the entropy profile is defined by
\begin{align}\label{EqProfile}
h(s):=\lim_{t\rightarrow \infty}-{1\over t}\log
\widetilde{P}_{st}(\widetilde{\omega}(0),\widetilde{\omega}(t))
=\lim_{t\rightarrow
\infty}-{1\over t}\int_{\widetilde{M}}\widetilde{P}_{t}(x,y)\log
\widetilde{P}_{st}(x,y)d\mu(y),
\end{align}
where $\widetilde P_t$ is the heat kernel on $\widetilde M$ and $x=\widetilde\omega(0)\in\widetilde M$.
The linear drift $\ell$ is defined by
\begin{align}
\ell:=&\lim_{t\to\infty}\frac{d_{\widetilde{M}}(\widetilde{\omega}(0),\widetilde{\omega}(t))}{t}
=\lim_{t\to\infty}\frac1t\int_{\widetilde{M}}d_{\widetilde{M}}(x,y)\widetilde{P}_t(x,y)d\mu(y).
\end{align}
Moreover, we introduce the weighted volume entropy $v$ for $\widetilde{M}$,
\begin{equation}\label{WVE}
v:=\lim_{r\to\infty}\frac{\log\mu(B_{\widetilde{M}}(\tilde{x},r))}{r}.
\end{equation}
where $B_{\widetilde{M}}(\tilde{x},r)$ is the geodesic ball of radius $r$ centered at $\tilde{x}$ in $\widetilde{M}$.
The bottom of the $L^2$ spectrum of the nonnegative operator
$-\widetilde L$ can be characterized as
\begin{equation}
  \lambda_0:=\lambda_0(\widetilde{M}):=\inf_{0\neq u\in C_c^{\infty}(\widetilde{M})} {\int_{\widetilde{M}}|\nabla u(x)|^2d\mu(x) \over  \int_{\widetilde{M}}u^2(x)d\mu(x)},
\end{equation}
where $C_c^{\infty}(\widetilde{M})$ is the space of smooth real-valued functions with compact support.

In the first part of this paper we prove inequalities among the above four quantities, which appeared in Avez \cite{AV72}, Guivarc'h \cite{Gu80}, Ledrappier \cite{Le83}, Kaimanovich \cite{Kai86,Kai98} and Vershik\cite{Ver99,Ver00} for Riemannian case.
\begin{theorem}\label{FI} We have
\begin{equation}
4\lambda_0\le h\le\ell v.
\end{equation}
\end{theorem}

Assume that $m>n$ is an integer. The heat kernel estimates of the second author
\cite{Li05, Li11a} give the following bounds for $h(s)$.
\begin{theorem}\label{FI3}
Assume $Ric_{m,n}(L)\ge-K$ for some $K\geq 0$, then for $s>0$, we have
\begin{equation}
{\ell^2\over{4s}}\leq h(s) \leq\frac1{4 s}\Big(\ell+\sqrt {(m-1)K}s\Big)^2.
\end{equation}
Taking $s=1$ for the lower bound and using $h=h(1)\leq h(s)$ by
nonnegativity of relative entropy (see \cite{Led96}), we obtain, after minimizing the upper bound,
\begin{equation}
{\ell^2\over{4}}\leq h\leq \sqrt{(m-1)K}\,\ell.
\end{equation}
\end{theorem}
\bre
The sharp estimate $\ell^2\le h$ is proved by Ledrappier \cite{Led10} for
the Laplace-Beltrami operator. It would be very interesting if one can
extend Ledrappier's result to the Witten Laplacian.
\ere

Motivated by the Brownian motion case, we estimate the linear drift for
symmetric diffusions under the curvature-dimension condition.
\begin{theorem}\label{FI4}
Let $\widetilde{M}$ be a regular cover of a compact $n$-dimensional
Riemannian manifold $(M,g)$, with $n\geq 2$. Let $K>0$ and
$m\in\mathbb N$, $m\geq n$ be such that
$$Ric_{m,n}(L)\geq -K.$$
Then the linear drift satisfies
\begin{equation}\ell\leq\sqrt{(m-1)K}.\end{equation}
\end{theorem}
\bco Under the same conditions as in Theorem \ref{FI4}, we have
\begin{equation}
4\lambda_0\le h\le (m-1)K.
\end{equation}
\eco
\begin{theorem}\label{FI5}
Let $(M,g)$ be a complete Riemannian manifold of $\mu$-weighted bounded
geometry as in \cite{Li11a}, with $\phi \in C_b^4(M)$, $\nabla^2\phi\in C_b^2(M)$ and
$d\mu=e^{-\phi}\,d\mathrm{vol}_g$. Suppose that $Ric(L):=Ric+\nabla^2\phi\geq 0$.
Then the following limit exists for every starting point $y\in M$:
\begin{equation}
h=h(y)=\lim_{t\rightarrow \infty}{H(\mu_t)\over t},
\end{equation}
where $u(x,t)=P_t(y,x)$, $d\mu_t=u(\cdot,t)\,d\mu$ and
$H(\mu_t)=-\int_M u(x,t)\log u(x,t)\,d\mu(x)$.
In the regular-cover setting above, the limit agrees with the AKV entropy
and is independent of the starting point by Theorem~\ref{Thm31}.
\end{theorem}

In the second part of this paper, we prove rigidity theorems for general complete Riemannian manifolds (not necessarily regular covers).
\begin{theorem}\label{JLW2}
Let $(M,g)$ be a complete Riemannian manifold, $\phi\in C^2(M)$,
and let $L=\Delta-\nabla\phi\cdot\nabla$. Suppose that $\mathrm{Ric}_{m,n}(L)\geq-K$,
where $K=\frac{n-1}{m-1}k$ with $k>0$ and $m\ge n\ge 2$, and that there
exists a positive $L$-harmonic function $u$ such that
$|\nabla\log u|\equiv \sqrt{(n-1)k}$. Then $M$ splits as $M=\mathbb{R}\times N$,
equipped with the warped product metric
\begin{align}
ds^2_M=dt^2+\exp\left(-2\sqrt{\frac{K}{m-1}}t\right)ds_N^2,
\end{align}
where $N$ is a complete $(n-1)$-dimensional Riemannian manifold. For $m>n$,
\begin{eqnarray}
{\rm Ric}_N(X^N, X^N)+\nabla_N^2\phi(X^N,X^N)\geq
\frac{\langle\nabla_N\phi, X^N\rangle_{g_N}^2}{m-n}
\qquad \forall X^N\in\Gamma(TN).
\end{eqnarray}
Here the tangential derivatives of $\phi$ are those of its restriction to
$N=\{t=0\}$. When $m=n$, the conclusion is $\mathrm{Ric}_N\geq 0$.
Moreover, $L$ has the following decomposition
\begin{align}\label{wp}
L=\frac{\partial^2}{\partial t^2}-\sqrt{(m-1)K}\frac{\partial}{\partial t}
+\exp\left(2\sqrt{\frac{K}{m-1}}t\right)\left(\Delta_{N}-\nabla_{N}\phi\cdot\nabla_{N}\right),
\end{align}
where $\Delta_N$ denotes the Laplacian on $N$.
\end{theorem}

In particular, when $m=n$ and $\phi\equiv C$, we recover Li-Wang's splitting theorem, 
which is indeed the inspiration of our paper. 

\begin{theorem} [Li-Wang \cite{LW}] Let $(M, g)$ be a complete Riemannian manifold with Ricci curvature bounded below by a constant $-K$, i.e., $Ric\geq -K$, where $K\in \mathbb{R}^+$ is a constant. Suppose that there exists a positive harmonic function $u$ (i.e., $\Delta u=0$) such that $|\nabla \log u|=\sqrt{(n-1)K}$. Then $M$ 
splits as $M=\mathbb{R}\times N$, which is equipped with the warped product metric
\begin{align}
ds^2_M=dt^2+\exp\left(-2\sqrt{\frac{K}{n-1}}t\right)ds_N^2,
\end{align}
where $N$ is a $n-1$ dimensional Riemannian manifold and the Ricci curvature on $N$ satisfies
\begin{eqnarray*}
{\rm Ric}_N(X^N, X^N)\geq 0 \ \ \ \ \forall X^N\in \Gamma(TN).
 \end{eqnarray*}
Moreover, $\Delta$ has the following decomposition
\begin{align}\label{wp-unweighted}
\Delta=\frac{\partial^2}{\partial t^2}-\sqrt{(n-1)K}\frac{\partial}{\partial t}
+\exp\left(2\sqrt{\frac{K}{n-1}}t\right)\Delta_{N},
\end{align}
where $\Delta_N$ denotes the Laplacian on $N$.
\end{theorem}

\begin{theorem}\label{JLW3}
Let $(M^n,g)$ be a compact Riemannian manifold with $Ric_{m,n}(L)\geq-K$,
where $m\geq n\geq 2$ and $K\geq 0$, and let $\pi:\widetilde{M}\to M$
be its universal covering. Then
\begin{eqnarray}
h\leq (m-1)K.\label{grad1}
\end{eqnarray}
In particular, when $K={(n-1)^2\over m-1}$, we have $h\leq (n-1)^2$.
Moreover, if $K={(n-1)^2\over m-1}$ and $h=(n-1)^2$, then
$\widetilde M$ splits as $\mathbb R\times N$ with the warped product metric of
Theorem~\ref{JLW2}.
\end{theorem}

By \eqref{grad1} and $4\lambda_0\leq h$, we have
$\lambda_0\leq{(m-1)K\over4}$,
which was proved previously by L.-F. Wang \cite{WLF}.
For related spectral rigidity results under weighted curvature bounds, see
Su and Zhang \cite{SZ12}.

 \begin{corollary}\label{JLW4}
Let $(M^n,g)$ be a compact Riemannian manifold with $Ric_{m,n}(L)\geq-K$,
$K={(n-1)^2\over m-1}$, and let $\pi:\widetilde{M}\to M$ be its universal covering.
Then $\lambda_0\leq{(m-1)K\over4}$. Moreover, if $\lambda_0={(m-1)K\over4}$,
then $\widetilde M$ splits as $\mathbb R\times N$ with the warped product
metric of Theorem~\ref{JLW2}.
\end{corollary}

\section{Entropy and the linear drift}
\subsection{The existence of entropy and linear drift}
In this subsection, we state the existence results of the entropy profile and the linear drift, and give various equivalent expressions. As the proofs are similar to the case of Brownian motion in \cite{KL07} and \cite{Led96}, we omit the details. 
\begin{theorem}\label{Thm21}
Given $x \in M$ and a lift $\widetilde x\in\widetilde M$, for
$\mathbb P_x$-almost every trajectory $\omega\in C(\mathbb R_+,M)$
lifted from $\widetilde x$, the linear drift $\ell\geq 0$ exists
such that
\begin{equation}\label{Eq26}
\ell:=\lim_{t\rightarrow\infty}{d_{\wi{M}}(\wi{\omega}(0),\wi{\omega}(t))\over
t}
\end{equation}
and
\begin{equation}\label{Eq27}
\ell=\lim_{t\rightarrow\infty}{1\over t}
\mathbb{E}_x\left[d_{\wi{M}}(\wi{\omega}(0),\wi{\omega}(t))\right]
=\lim_{t\rightarrow\infty}{1\over t} \cdot
\int_{\wi{M}}d_{\wi{M}}(\wi x,y) \wi{P}_t(\wi x,y) d\mu(y).
\end{equation}
There is an integral expression for $\ell$,
\begin{equation}\label{Eq28}
\ell=\lim_{t\rightarrow\infty}{1\over t}
\mathbb{E}_{\mu}\left[d_{\wi{M}}(\wi{\omega}(0),\wi{\omega}(t))\right]=\lim_{t\rightarrow\infty}{1\over
t} \cdot \int_{\wi{M}_0\times \wi{M}}d_{\wi{M}}(x,y)
\wi{P}_t(x,y)d\mu(x) d\mu(y).
\end{equation}
\end{theorem}

\begin{theorem}\label{Thm31}
Given $x\in M$ and a lift $\widetilde x\in\widetilde M$, for
$\mathbb P_x$-almost every trajectory $\omega\in C(\mathbb R_+,M)$
lifted from $\widetilde x$, the entropy profile
$h(\cdot):(0,+\infty)\rightarrow [0,+\infty)$ exists such that
\begin{equation}\label{Eq321}
h(s):=\lim_{t\rightarrow \infty}-{1\over t}\log
\wi{P}_{st}(\wi{\omega}(0),\wi{\omega}(t))
\end{equation}
and
\begin{equation}\label{Eq322}
h(s)=\lim_{t\rightarrow \infty}\mathbb{E}_x\left[-{1\over t}\log
\wi{P}_{st}(\wi{\omega}(0),\wi{\omega}(t))\right]=\lim_{t\rightarrow
\infty}-{1\over t}\int_{\wi{M}}\wi{P}_{t}(\wi x,y)\log
\wi{P}_{st}(\wi x,y)d\mu(y).
\end{equation}
There is an integral expression for $h(s)$,
\begin{equation}\label{Eq323}
h(s)=\lim_{t\rightarrow \infty}\mathbb{E}_{\mu}\left[-{1\over t}\log
\wi{P}_{st}(\wi{\omega}(0),\wi{\omega}(t))\right]=\lim_{t\rightarrow
\infty}-{1\over t}\int_{\wi{M}_0\times\wi{M}}\wi{P}_{t}(x,y)\log
\wi{P}_{st}(x,y)d\mu(x)d\mu(y).
\end{equation}
\end{theorem}

\subsection{Some inequalities of Kaimanovich entropy}
In this subsection, we first prove the fundamental inequality $h\le \ell v$.
\begin{proof}[\bf{Covering argument for $h\leq\ell v$}]
This argument uses the covering-number characterization
$h=\lim_{t\to\infty}t^{-1}\log N(x,t,\delta)$, when available
(see \cite{Kai86} for Brownian motion).
Given any $x\in M$, fix its lift $\widetilde{x}\in\widetilde M$. For $0<\delta<1$,
let $N(x,t,\delta)$ be the least cardinality of a set $A_t\subset\widetilde M$
such that $\mathbb P_x\{d_{\widetilde M}(\widetilde\omega(t),A_t)\le 1\}\geq\delta$.
For $\epsilon>0$, let
$$\Omega_t=\left\{\omega:\omega\in C(\mathbb{R}_+,M), \left|{d_{\wi{M}}(\wi{\omega}(0),\wi{\omega}(t))-\ell t\over
t}\right|\leq \epsilon \right\}.$$
By Theorem \ref{Thm21}, for all sufficiently large $t>{1\over\epsilon}$,
we have $\mathbb P_x(\Omega_t)>1-\epsilon$.
Let $$E_t=\{\wi{\omega}(t):\widetilde{\omega}(0)=\wi{x}, \omega \in
\Omega_t\}\subset\wi{M}.$$ Since $E_t\subset
B_{\widetilde{M}}(\widetilde{x},(\ell+\epsilon)t)$, by the Vitali covering lemma,
we can choose $A_t\subset E_t$ such that
$$E_t\subset
\cup_{x\in A_t}B_{\widetilde{M}}(x,1)$$ and
$$B_{\widetilde{M}}(x,{1\over3})\cap B_{\widetilde{M}}(y,{1\over3})=\varnothing, x, y\in
A_t,\ x\neq y.$$ Let $\delta>0$ be such that
$$1-\epsilon>\delta>0$$ and since
$$\mathbb{P}_x\{\omega:d_{\widetilde{M}}(\widetilde{\omega}(t),A_t)\leq1\}\geq
1-\epsilon > \delta,$$ 
by the definition of $N(x,t,\delta)$, we have $$N(x,t,\delta)\leq\#A_t.$$ 
On the other hand,
\begin{align*}
\#A_t\cdot\min_{y\in\widetilde{M}}\mu\left(B_{\widetilde{M}}(y,{1\over3})\right)\leq\mu\left(\bigcup_{x\in A_t}B_{\widetilde{M}}(x,1)\right)
\leq\mu\left(B_{\widetilde{M}}(\widetilde{x},(\ell+2\epsilon)t)\right)
\leq e^{(\ell+2\epsilon)t(v+\epsilon)}.
\end{align*}
We can conclude that
\begin{align*}
h=\lim_{t\rightarrow \infty}{1\over t}\log N(x,t,\delta)
\leq \limsup_{t\rightarrow \infty}{1\over t}\log \#A_t
\leq (\ell+2\epsilon)(v+\epsilon).
\end{align*}
By the arbitrariness of $\epsilon$, we have the desired result.
\end{proof}
The following proof of the fundamental inequality uses the heat kernel directly.
\begin{proof}[\bf{Proof of Theorem \ref{FI}}]
For $\epsilon>0$, let
$$\Omega_t'=\left\{\omega:\omega\in C(\mathbb{R}_+,M), \left|{-\log \wi{P}_t(\wi{\omega}(0),\wi{\omega}(t))-ht\over
t}\right|\leq \epsilon \right\},$$ and $\Omega_t$ as in the first
proof of the theorem. For large $t$, by the definition of the volume
entropy, we have
\begin{align*}
\quad\mathbb{P}_x(\Omega_t\cap\Omega_t')
&\leq \int_{\{y\in \wi{M}: d_{\wi{M}}(\wi{x},y)\in
[(\ell-\epsilon)t,(\ell+\epsilon)t]\}} e^{-(h-\epsilon)t}\mu(dy)\\
&\leq
e^{-(h-\epsilon)t}\mu\left(B_{\wi{M}}(\wi{x},(\ell+\epsilon)t)\right)\\
&\leq e^{[(v+\epsilon)(\ell+\epsilon)-(h-\epsilon)]t}.
\end{align*}
By the Theorem {\ref{Thm21}} and {\ref{Thm31}}, we have
\begin{align*}
\lim_{t\rightarrow \infty}\mathbb{P}_x(\Omega_t\cap\Omega_t')=1.
\end{align*}
Thus
$$(v+\epsilon)(\ell+\epsilon)-(h-\epsilon)\geq 0,$$
and by the arbitrariness of $\epsilon$, we have that $$h\leq \ell
v.$$
The proof of $4\lambda_0\leq h$ is analogous to Lemma 4.2 in \cite{Wa08}.
For $\epsilon>0$ and $x\in\widetilde M$, we have
\begin{align*}
&\quad -{1\over t}\int_{\wi{M}}\wi{P}_{t}(x,y)\log
\wi{P}_{t}(x,y)d\mu(y)+{1\over
t}\int_{\wi{M}}\wi{P}_{\epsilon}(x,y)\log
\wi{P}_{\epsilon}(x,y)d\mu(y)\\
&=-{1\over
t}\int_{\wi{M}}\int_{\epsilon}^t\partial_r\wi{P}_{r}(x,y)[1+\log
\wi{P}_{r}(x,y)]drd\mu(y)\\
&=-{1\over t}\int_{\wi{M}}\int_{\epsilon}^tL_y\wi{P}_{r}(x,y)[1+\log
\wi{P}_{r}(x,y)]drd\mu(y)\\
&={1\over
t}\int_{\epsilon}^t\int_{\wi{M}}{|\nabla_y\wi{P}_{r}(x,y)|^2\over
\wi{P}_{r}(x,y)}d\mu(y)dr\\
&={4\over
t}\int_{\epsilon}^t\int_{\wi{M}}\left|\nabla_y\sqrt{\wi{P}_{r}(x,y)}\right|^2d\mu(y)dr\\
&\geq{4\lambda_0(\wi{M})\over
t}\int_{\epsilon}^t\int_{\wi{M}}\wi{P}_{r}(x,y)d\mu(y)dr\\
&={4\lambda_0(\wi{M})(t-\epsilon)\over
t}.
\end{align*}
Letting $t\rightarrow \infty$, we have the desired result.
\end{proof}

\begin{proof}[\bf{Proof of Theorem \ref{FI3}}]
\emph{Lower bound}. Since $Ric_{m,n}(L)\geq -K$,
we have the following heat kernel upper bound (see \cite[Theorem 5.4]{Li05}).
For every $\epsilon>0$, there exists a constant $C_1(\epsilon)>0$ such that for all
$t>0$ and $x,y\in \wi{M}$,
\begin{align*}
\wi{P}_t(x,y)\leq
C_1(\epsilon)\mu^{-{1\over2}}(B_{\wi{M}}(x,\sqrt
t))\mu^{-{1\over2}}(B_{\wi{M}}(y,\sqrt t))
 \cdot
\exp{\Big(-{d_{\wi{M}}^2(x,y)\over(4+\epsilon)t}+\alpha \epsilon
Kt\Big)}.
\end{align*}
By Theorems \ref{Thm21} and \ref{Thm31} and the definition of $v$ in \eqref{WVE},
given $x \in M$, for $\mathbb P_x$-almost every trajectory $\omega\in C(\mathbb R_+,M)$,
we have
\begin{align*}
h(s)=\lim_{t\rightarrow \infty}-{1\over t}\log
\wi{P}_{st}(\wi{\omega}(0),\wi{\omega}(t))\geq
{\ell^2\over{(4+\epsilon)s}}-\alpha \epsilon sK.
\end{align*}
By the arbitrariness of $\epsilon$, we have the lower bound.

\vspace{2mm}

\emph{Upper bound}. Under the same condition $Ric_{m,n}(L)\geq -K$,
the heat kernel satisfies the following lower bound (see \cite[Theorem 3.1]{Li11a}).
For every $\epsilon>0$, there exists a constant $C_2(m,\epsilon)>0$ such that for all
$t>0$ and $x,y\in\wi M$,

\begin{align*}
\wi{P}_t(x,y)\geq& C_2(m,\epsilon)\mu^{-1}(B_{\wi{M}}(y,\sqrt
t))\cdot \exp{\left(-(1+\epsilon){d_{\wi{M}}^2(x,y)+(m-1)Kt^2\over 4t}\right)}\\
& \hskip2cm \cdot \left({\sqrt{ K/(m-1)} d_{\wi{M}}(x,y)}\over{\sinh(\sqrt{ K/(m-1)}
d_{\wi{M}}(x,y))}\right)^{{m-1}\over 2}.
\end{align*}
At $K=0$ the factor involving $\sinh$ is interpreted by continuity.
The volume factors at time $st$ contribute $o(t)$ to the logarithmic bounds,
uniformly in their centers by cocompactness and \eqref{WVE}.
By Theorems \ref{Thm21} and \ref{Thm31}, for $\mathbb P_x$-almost every
trajectory $\omega\in C(\mathbb R_+,M)$, we have
\begin{align*}
h(s)=\lim_{t\rightarrow \infty}-{1\over t}\log
\wi{P}_{st}(\wi{\omega}(0),\wi{\omega}(t))\leq
(1+\epsilon){\ell^2\over4s}+{\sqrt {(m-1)K} \ell\over
2}+(1+\epsilon){(m-1)Ks\over4}.
\end{align*}
By the arbitrariness of $\epsilon$, we have the upper bound.
\end{proof}
Let $g(\lambda)$ be the Legendre transformation of $h(s)$, that is
\begin{equation}\label{Leg}
g(\lambda):=\inf\limits_{s>0}\{h(s)-\lambda s\},
\end{equation} using the formula \eqref{Leg}, the proof of estimate of $g(\lambda)$ follows
from Theorem \ref{FI3}.

\begin{corollary}
For $\lambda\leq{(m-1)K\over4}$, we have
\begin{equation}
g(\lambda)\leq
{\sqrt{(m-1) K }\ell\over 2}+\ell\sqrt{{(m-1)K\over4}-\lambda}.
\end{equation}
For $\lambda\leq0$, we have $\ell\sqrt{-\lambda}\leq g(\lambda)$.
For $\lambda>{(m-1)K\over4}$, we have $g(\lambda)=-\infty$.
\end{corollary}

\begin{corollary}
Under the above conditions, we have
\begin{description}
  \item[(1)] \begin{equation}\label{Eq111}
\lambda_0\leq{(m-1)K\over4},
\end{equation}
  \item[(2)] \begin{equation}
h=0\Leftrightarrow \ell=0.
\end{equation}
  \item[(3)] \begin{equation}\label{Eq601}
\ell=\lim_{s\rightarrow 0}2\sqrt{sh(s)}=\lim_{\lambda \rightarrow
-\infty}{g(\lambda)\over\sqrt{-\lambda}}
\end{equation}
\end{description}
\end{corollary}

\begin{corollary}\label{Cor33}
Let $G$ be a finite group of deck transformations of $\widetilde M$
such that $G\backslash\widetilde M$ is also a regular cover of the compact
manifold $M$. Then
\begin{description}
  \item[(1)] The entropy profiles of $\widetilde M$ and $G\backslash\widetilde M$ agree.
  \item[(2)] $\ell(G\backslash \widetilde{M})=\ell(\widetilde{M})$;
  \item[(3)] $v(G\backslash \widetilde{M})=v(\widetilde{M})$.
\end{description}
\end{corollary}
\begin{proof}

$(\romannumeral1)$ Apply the heat kernel identity \eqref{ghk} to the finite covering over
$G\backslash\wi M$. By invariance,
$\wi P_{st}(\wi x,g\wi\omega(t))=\wi P_{st}(g^{-1}\wi x,\wi\omega(t))$.
The almost-sure limit in Theorem~\ref{Thm31} for this last kernel holds also
under $\mathbb{\wi P}_{\wi x}$. Indeed, the tail of the path from time $1$
has equivalent laws under the starting points $\wi x$ and $g^{-1}\wi x$,
by positivity of the heat kernel at time $1$.
The exponent of the finite sum is therefore the same exponent $h(s)$.

$(\romannumeral2)$ By \eqref{Eq601} and invariance of the entropy profile,
we have $\ell(G \backslash \wi M)=\ell(\wi M)$.

$(\romannumeral3)$ We use the same notation $\mu$ for the two measures.
Let $\pi:(\wi M,\wi x)\rightarrow(G\backslash\wi M,x)$ denote the quotient map.
Every point in the quotient has $\#G$ preimages, and $\pi$ is a local isometry.
For $r>0$, the ball $B_{\wi M}(\wi x,r)$ projects onto
$B_{G\backslash\wi M}(x,r)$. The measures of these balls therefore satisfy
\begin{align*}
\mu(B_{G\backslash\wi M}(x,r))
\leq \mu(B_{\wi M}(\wi x,r))
\leq \#G\,\mu(B_{G\backslash\wi M}(x,r)).
\end{align*}
By the definition of the weighted volume entropy, $v(G\backslash\wi M)=v(\wi M)$.

\end{proof}

We take the Brownian motions on the real hyperbolic spaces as
examples for our theoretical results.
\begin{example}[\cite{Led10}] \label{Eg1} 
For the Brownian motions on the real hyperbolic spaces
$\mathbb{H}^{n+1}$ with constant sectional curvature $-1$ and generator $\Delta$, we have $\ell=v=n,$
$$h(s)={n^2\over4}\Big({1\over s}+2+s\Big),\ \ s>0,$$
and
\begin{eqnarray*}g(\lambda)=\left\{\begin{array}{cl}\displaystyle {n^2\over2}+{n\over2}{\sqrt{n^2-4\lambda}}, &\mbox{if
}\displaystyle \lambda\leq{n^2\over4},\\
\displaystyle-\infty,&\mbox{if }\displaystyle \lambda>{n^2\over4},\\
\end{array}\right.
\end{eqnarray*}
hence $\lambda_0={n^2\over4}.$
\end{example}

\begin{proof}
The exact computation is on $\mathbb{H}^{n+1},$ since we have the precise heat kernel estimate.
We first compute the volume entropy $v$. The Riemannian measure
$\mathrm{vol}_g$ is given in polar coordinates by
$$d\mathrm{vol}_g=\sinh^n(r)\,dr\,d\theta,$$
where $d\theta$ stands for the Riemannian volume measure on the $n$
dimensional sphere $\mathbb{S}^{n}$ with radius $1$ (see \cite{Gri09},
Lemma 3.22, p.~80). For any $\wi{x}\in \mathbb{H}^{n+1}$, the
l'H\^opital's rule implies
\begin{align*}
v&=\lim_{r\rightarrow \infty}{\log
\mathrm{vol}_g(B_{\mathbb{H}^{n+1}}(\wi{x},r))\over r}\\
&=\lim_{r\rightarrow \infty}{1\over r}{\log
\left[\int_{\mathbb{S}^n} d\theta \cdot \int_0^r\sinh(t)^ndt \right]}\\
&=\lim_{r\rightarrow \infty}{\sinh(r)^n \over \int_0^r\sinh(t)^ndt }\\
&=\lim_{r\rightarrow \infty}{n\sinh(r)^{n-1}\cosh(r) \over \sinh(r)^n }\\
&=n.
\end{align*}
Now we compute the linear drift $\ell$. Let
$r(\wi{X}_t)=d_{\mathbb{H}^{n+1}}(\wi{X}_0,\wi{X}_t)$, by Ito's
formula, we have
\begin{align*}
r(\wi{X}_t)=r(\wi{X}_0)+\beta_t+\int_0^t n\coth(r(\wi{X}_s))ds-L_t,
\end{align*}
where $\beta_t$ is a Brownian motion with quadratic variation $2t$
under $\mathbb{\wi{P}}_{\wi{x}}$, and $L_t$ increases only on the cut locus.
On $\mathbb H^{n+1}$, $L_t=0$ since the cut locus is empty.
Almost surely $\beta_t/t\to0$, and $r(\wi X_t)\to\infty$ by transience
\cite{Gri99}. Applying l'H\^opital's rule to the time integral gives
\begin{align*}
\ell&=\lim_{t\rightarrow\infty}\frac{r(\wi X_t)}{t}\\
&=\lim_{t\rightarrow\infty}\frac1t\int_0^t n\coth(r(\wi X_s))\,ds
=\lim_{t\rightarrow\infty}n\coth(r(\wi X_t))=n.
\end{align*}
We compute the entropy in two ways. The inequalities $\ell^2\leq h\leq\ell v$
give $h=n^2$. The second way uses the heat kernel estimates
\cite[Theorem 5.7.2]{Dav89}. The heat kernel on $\mathbb H^{n+1}$ depends on
$\wi x,\wi y$ through $d=d_{\mathbb H^{n+1}}(\wi x,\wi y)$. We have
$${c_n}^{-1}h_{n+1}(t,d)\leq\wi{P}_t^{\mathbb{H}^{n+1}}(d)\leq c_nh_{n+1}(t,d),$$
where $c_n$ is a constant and $$h_{n+1}(t,d)=(4\pi t)^{-{(n+1)/2}}\exp\left(-{n^2t\over
4}-{nd\over 2}-{d^2\over 4t}\right)\cdot(1+d+t)^{n/2-1}(1+d).$$
Using $\ell=n$ in the formula for $h(s)$ gives the stated profile.
\end{proof}

\begin{proof}[\textbf{Proof of Theorem \ref{FI5}}]
For the fundamental solution $u(x,t)$ to the weighted heat equation
$\partial_tu=Lu$, denote the Boltzmann type entropy
\begin{equation*}
H(\mu_t)=-\int_M u(x,t)\log u(x,t) d\mu(x)
\end{equation*}
Under the assumptions in the {Theorem \ref{FI5}}, we have (see \cite{Li11a})
\begin{equation}\label{EntD1}
{\partial\over\partial t}H(\mu_t)=-\int_M u(x,t)L\log u(x,t)d\mu(x)
\end{equation}
and
\begin{equation}\label{EntD2}
{\partial^2\over\partial t^2}H(\mu_t)=-2 \int_M (|\nabla^2\log u|^2+
Ric(L)(\nabla \log u, \nabla \log u))u d\mu \leq 0.
\end{equation}
By \eqref{EntD1} and integration by parts,
$\partial_t H(\mu_t)=\int_M u|\nabla\log u|^2\,d\mu\geq 0$.
Equation \eqref{EntD2} shows that this derivative has a finite limit at infinity.
By l'H\^opital's rule,
\begin{align*}
\lim_{t\rightarrow \infty}\frac{H(\mu_t)}{t}
&=\lim_{t\rightarrow \infty}\partial_t H(\mu_t)
=-\lim_{t\rightarrow \infty}\int_M u(x,t)L\log u(x,t)\,d\mu(x).
\end{align*}
\end{proof}

\subsection{Estimate of the linear drift}
\begin{proof}[\bf{Proof of Theorem \ref{FI4}}]
We adapt  the method in \cite{Li05, Li11a} using  the argument of Debiard, Gaveau and Mazet
based on Malliavin's comparison theorem for one-dimensional stochastic differential equations.
Let $r_{\wi{M}}(\wi{\omega}(t))=d_{\wi{M}}(\wi{\omega}(0),\wi{\omega}(t))$. By 
\cite{Li05, Li11a}, we have
\begin{align}\label{Eq211}
r_{\wi{M}}(\wi{\omega}(t))=r_{\wi{M}}(\wi{\omega}(0))+\beta_t+\int_0^t
Lr_{\wi{M}}(\wi{\omega}(s))ds-L_t,
\end{align}
where $\beta_t$ is a Brownian motion with quadratic variation $2t$ under
$\mathbb{\wi{P}}_{\wi{x}}$, and $L_t$ is a nondecreasing process
which is increasing only on $\{t:\wi{\omega}(t) \in cut(\wi{\omega}(0))\}$. 

Let $\overline{X}_t$ be the
 Brownian motion generated by the Laplacian operator  $\ol{\Delta}$ with the initial point $\ol{x}$ 
 on  $\mathbb{H}^{m,K/(m-1)}$, which is the space model with  constant sectional curvature 
  $-{K/(m-1)}$.
Let $\bar r(\overline X_t)=d_{\mathbb H^{m,K/(m-1)}}(\ol X_0,\overline X_t)$.
Write $\mathbb{\overline P}_{\overline x}$ for the law of $\overline X_t$
on $\mathbb H^{m,K/(m-1)}$. By It\^o's formula,
\begin{align*}
\ol{r}(\ol{X}_t)=\ol{r}(\ol{X}_0)+\ol{\beta}_t+\int_0^t
\ol{\Delta}(\ol{r}(\ol{X}_s))ds-\ol{L}_t,
\end{align*}
where $\ol{\beta}_t$ is a Brownian motion with quadratic variation $2t$ under
$\mathbb{\ol{P}}_{\ol{x}}$, and $\ol{L}_t$ is a nondecreasing
process which is increasing only on $\{t:\ol{X}_t\in cut(\ol{x})\}$.

Under the curvature-dimension condition $Ric_{m,n}(L)\geq -K$,
by the generalized Laplacian comparison theorem (see \cite{BQ}, \cite{Li05}), we have that
$$Lr\leq\bar{\Delta}r.$$
Then by the comparison theorem of one-dimensional SDE due to Malliavin \cite{Ma74}, see also \cite{IK82}, we have
$$r_{\wi{M}}(\wi{\omega}(t))\leq \ol{r}(\ol{X}_t), \ \ \forall t>0.$$
Hence by the {Theorem \ref{Thm21}}, using $\ell=\lim_{t\rightarrow\infty}{d_{\wi{M}}(\wi{\omega}(0),\wi{\omega}(t))\over
t}$, we have the following comparison theorem
\begin{eqnarray}
\ell(\wi{M})\leq \ell(\mathbb{H}^{m,K/(m-1)}). \label{comparison-drift}
\end{eqnarray}

Note that on $\mathbb{H}^{m,K/(m-1)}$, $\ol{\Delta}r=\sqrt{(m-1)K}\coth (\sqrt{K/(m-1)}r)$. By 
Ledrappier's calculation as 
mentioned  in Example \ref{Eg1}, we have $$\ell(\mathbb{H}^{m,K/(m-1)})=\sqrt{(m-1)K}.$$
Combining this with $(\ref{comparison-drift})$, we have the estimates on the linear drift.

\end{proof}

\section{Rigidity Theorem }

In this section, we prove the rigidity theorem for the AKV entropy for the Witten Laplacian $L$ 
and $L$-symmetric diffusion processes on complete Riemannian manifolds with weighted volume measure, which extend previous results for the usual Laplacian and standard Brownian motion 
on complete Riemannian manifolds due to Ledrappier \cite{Led10} and Li-Wang \cite{LW}. 

\ble (\cite{Li05}) Let $(M,g)$ be a weighted Riemannian manifold with
$Ric_{m,n}(L)\geq-K$, $m\geq n\geq 2$ and $K\geq0$. Let $u>0$ satisfy
$Lu=0$ and set $f=\log u$. On $\{|\nabla f|>0\}$, we have
\begin{align}\label{Gradest}
{1\over2}L|\nabla f|^2\geq {m\over{4(m-1)}}{{|\nabla|\nabla f|^2|^2}\over |\nabla f|^2}+{1\over{m-1}}|\nabla f|^4
-{{m-2}\over{m-1}}\langle \nabla|\nabla f|^2, \nabla f \rangle -K|\nabla f|^2.
\end{align}
\ele
This lemma was first proved in \cite{Li05}. As we shall use a key step in the proof to derive the rigidity theorem (Theorem \ref{JLW2}), we give a simple version of the proof below.

\begin{proof}
Since $Lu=0$ and $f=\log u$, we have $Lf=-|\nabla f|^2$.
The Bakry-\'Emery Bochner formula gives
\begin{align}\label{LBochner}
\frac12L|\nabla f|^2=|\nabla^2f|^2+{\rm Ric}(L)(\nabla f,\nabla f)+\langle\nabla Lf,\nabla f\rangle.
\end{align}
 By an analogous argument in \cite{LW}, choosing an orthonormal frame $\{e_1,\cdots, e_n\}$ such that $|\nabla f|e_1=\nabla f$, we have
\begin{align}\label{h1}
|\nabla|\nabla f|^2|^2=4\sum_{i=1}^n\Big(\sum_{j=1}^nf_{ji}f_j\Big)^2
=4f_1^2\sum_{i=1}^nf_{1i}^2=4|\nabla f|^2\sum_{i=1}^nf_{1i}^2.
\end{align}
Moreover, the Cauchy-Schwarz inequality implies
\begin{align}\label{hessian1}
|\nabla^2f|^2\ge&f^2_{11}+2\sum^n_{\alpha=2}f^2_{1\alpha}+\sum^n_{\alpha=2}f^2_{\alpha\alpha}\\
\label{hessian2}\ge&f^2_{11}+2\sum^n_{\alpha=2}f^2_{1\alpha}+\frac{\Big(\sum^n\limits_{\alpha=2}f_{\alpha\alpha}\Big)^2}{n-1}\\
=&f^2_{11}+2\sum^n_{\alpha=2}f^2_{1\alpha}+\frac{\Big(Lf+f_1\phi_1-f_{11}\Big)^2}{n-1}\notag\\
=&f^2_{11}+2\sum^n_{\alpha=2}f^2_{1\alpha}+\frac{\Big(|\nabla f|^2+f_{11}-f_1\phi_1\Big)^2}{n-1}\notag\\
\ge&\frac{m}{m-1}\sum^n_{i=1}f_{1i}^{\,2}+\frac1{m-1}|\nabla f|^4+\frac2{m-1}|\nabla f|^2f_{11}-\frac{(f_1\phi_1)^2}{m-n}.\label{hessian}
\end{align}
where, for $m>n$, we used the inequality
 \begin{equation}\label{Cauchy}
 (a-b)^2\ge\frac{a^2}{1+\alpha}-\frac{b^2}{\alpha},\quad\alpha=\frac{m-n}{n-1}.
 \end{equation}
 Moreover, when \eqref{Cauchy} is an equality,
 \begin{equation}\label{Cauchy2}
 a=\frac{1+\alpha}{\alpha}b=\frac{m-1}{m-n}b.
 \end{equation}
For $m=n$ the weight is constant, and the term with denominator $m-n$
in \eqref{hessian} is omitted.
Applying the identity
\begin{align*}
2f_{11}f_1=e_1(|\nabla f|^2)=\left\langle\nabla|\nabla f|^2,\frac{\nabla f}{|\nabla f|}\right\rangle,
\end{align*}
we get
\begin{align}\label{h11}
f_{11}=\frac{\langle\nabla|\nabla f|^2,\nabla f\rangle}{2|\nabla f|^2}.
\end{align}
Substituting \eqref{h1},\eqref{h11} and \eqref{hessian} into \eqref{LBochner} and using ${\rm Ric}_{m,n}(L)\ge-K$, we get \eqref{Gradest}.
Indeed, set $f=\log u$, \eqref{Gradest} is equivalent to the estimate \eqref{LiEst} for $u$ of Lemma 2.1 in \cite{Li05},
\begin{equation}\label{LiEst}
L|\nabla u|\cdot |\nabla u| \geq {1\over{m-1}} |\nabla|\nabla u||^2-K |\nabla u|^2.
\end{equation}
\end{proof}
\begin{proof}[\bf{Proof of Theorem \ref{JLW2}}]
Now, if $|\nabla f|=\sqrt{(n-1)k}$ for any positive constant $k$, identity \eqref{h11} implies $f_{11}=0$.
Moreover, inequality \eqref{Gradest} and the condition $K=\frac{(n-1)k}{m-1}$ yield that,
\begin{align}
0\ge&\frac{|\nabla f|^4}{m-1}-K|\nabla f|^2
=\frac{(n-1)^2k^2}{m-1}-K(n-1)k=0.
\end{align}
All the inequalities in \eqref{hessian1}--\eqref{hessian} are therefore
equalities. In particular,
$$f_{ij}=0 \quad\textrm{for all}\quad 1\leq i\neq j\leq n,$$
and $f_{22}=f_{33}=\ldots=f_{nn}$. The Cauchy-Schwarz equality in
\eqref{hessian2} and, for $m>n$, \eqref{Cauchy2} give
\begin{align*}
f_{\alpha\beta}
&={\delta_{\alpha\beta}\over n-1}\Delta f \\
&={\delta_{\alpha\beta}\over{n-1}}(Lf+\nabla f \cdot \nabla \phi)\\
&={\delta_{\alpha\beta}\over{n-1}}\left[-(n-1)k+f_1\phi_1\right]\\
&={\delta_{\alpha\beta}\over{n-1}}\left[-(n-1)k+\frac{m-n}{m-1}(n-1)k\right]\\
&=-K\delta_{\alpha\beta} \ \ \ \ \ \textrm{for all}\ \ \ 2\leq \alpha, \beta\leq n.\\
\end{align*}
Hence the Hessian of $f$ is
$$
\arraycolsep5pt
\nabla^2 f=\begin{pmatrix}0&0\\0&-KI_{n-1}\end{pmatrix}.
$$
where $I_{n-1}$ denotes the $(n-1)\times (n-1)$ identity matrix.
Because $e_1$ is the unit normal to the level set of $f$, we can compute the second fundamental form of the level set by (see (1.93) in \cite{CLN})
\begin{align*}
\textrm{\uppercase\expandafter{\romannumeral2}}_{\alpha\beta}={f_{\alpha\beta}\over |\nabla f|}=-\frac{K}{\sqrt{(n-1)k}}\delta_{\alpha\beta}
=-\sqrt{\frac{K}{m-1}}\delta_{\alpha\beta}.
\end{align*}
Take $t=0$ on the level set $N$ and choose $t$ increasing along
$e_1=\nabla f/|\nabla f|$. The normal flow, as in \cite{LW,CC}, gives the
warped product $M=\mathbb R\times N$ with metric
\begin{align}
ds^2_M=dt^2+\exp\left(-2\sqrt{\frac{K}{m-1}}t\right)ds_N^2,\label{warp}
\end{align}
where $t\in \mathbb{R}$, and $ds_N^2$ denotes the induced Riemannian metric on $N$.
By \cite{BS}, using the relationship of Ricci curvature on warped product $ds^2_M=dt^2+\varphi^2(t)ds_N^2$, we have
\begin{align*}
{\rm Ric}_M(X,Y)=&-(n-1)\frac{\varphi''}{\varphi}g_{\mathbb{R}}(X, Y),\\
{\rm Ric}_M(V,W)=&{\rm Ric}_N(V,W)-\left(\frac{\varphi''}{\varphi}+
(n-2)\Big(\frac{\varphi'}{\varphi}\Big)^2\right)\varphi^2g_N(V,W).
\end{align*}
where $X,Y$ are horizontal vectors in the $t$-direction, $g_{\mathbb{R}}(X,Y)=dt(X)dt(Y)$, and $V,W$ are vertical vectors along the $N$-direction.

For warped product metric in \eqref{warp}, $\varphi=e^{-\sqrt{\frac{K}{m-1}}t}$.
From the equality above, $f_1\phi_1=\frac{m-n}{m-1}(n-1)k$.
Consequently $\phi'=(m-n)\sqrt{K/(m-1)}$, so the tangential derivatives
of $\phi$ are independent of $t$.

\begin{align*}
\arraycolsep5pt
{\rm Ric}=\begin{pmatrix}-\dfrac{n-1}{m-1}K&0\\[2pt]0&{\rm Ric}_N-\dfrac{n-1}{m-1}K\varphi^2g_N\end{pmatrix}.
\end{align*}
For the remaining terms, the warped product connection gives the following
formulas in the product splitting.
\begin{align*}
\nabla\phi&=\phi'e_1+\varphi^{-2}\nabla_N\phi,\\
\nabla^2\phi&=\left(
\begin{array}{c|c}
0 & -\dfrac{\varphi'}{\varphi}\langle\nabla_N\phi,\cdot\rangle_{g_N}\\[2pt]
\hline
-\dfrac{\varphi'}{\varphi}\langle\nabla_N\phi,\cdot\rangle_{g_N}
 & \nabla_N^2\phi+\varphi\varphi'\phi'\,g_N
\end{array}
\right),\\[2pt]
d\phi\otimes d\phi&=\left(
\begin{array}{c|c}
(\phi')^2 & \phi'\langle\nabla_N\phi,\cdot\rangle_{g_N}\\
\hline
\phi'\langle\nabla_N\phi,\cdot\rangle_{g_N} &
\langle\nabla_N\phi,\cdot\rangle_{g_N}\otimes\langle\nabla_N\phi,\cdot\rangle_{g_N}
\end{array}
\right).
\end{align*}
Thus
\begin{align*}
{\rm Ric}(L)=\left(
\begin{array}{c|c}
-\frac{n-1}{m-1}K & \sqrt{\frac{K}{m-1}}\langle\nabla_N\phi,\cdot\rangle_{g_N}\\
\hline
\sqrt{\frac{K}{m-1}}\langle\nabla_N\phi,\cdot\rangle_{g_N} &
{\rm Ric}_N+\nabla_N^2\phi-K\varphi^2g_N
\end{array}
\right).
\end{align*}
For $m>n$, subtracting $d\phi\otimes d\phi/(m-n)$ cancels the mixed
terms and yields
\begin{align*}
{\rm Ric}_{m,n}(L)=\left(
\begin{array}{c|c}
-K & 0\\
\hline
0 & {\rm Ric}_N+\nabla_N^2\phi-K\varphi^2g_N
-\dfrac{\langle\nabla_N\phi,\cdot\rangle_{g_N}\otimes\langle\nabla_N\phi,\cdot\rangle_{g_N}}{m-n}
\end{array}
\right).
\end{align*}
In particular, for the tangential component $X^N$ of a vector field $X$ on $M$,
\begin{align*}
{\rm Ric}_{m,n}(L)(X^N,X^N)
&={\rm Ric}_N(X^N,X^N)+\nabla_N^2\phi(X^N,X^N)
-K\varphi^2g_N(X^N,X^N)\\
&\quad-\frac{\langle\nabla_N\phi,X^N\rangle_{g_N}^2}{m-n}.
\end{align*}
Using $\mathrm{Ric}_{m,n}(L)(X^N,X^N)\geq-K\varphi^2g_N(X^N,X^N)$ gives the stated
bound on $N$. For $m=n$ and $\phi$ constant, the preceding formula for
$\mathrm{Ric}(L)$ gives $\mathrm{Ric}_N\geq 0$, as in \cite{LW}.
Combining \eqref{warp} and the following formula for $L$ in the warped product
\begin{equation}
L=\frac{\partial^2}{\partial t^2}+\Big((n-1)\frac{\varphi'}{\varphi}-\phi'\Big)\frac{\partial}{\partial t}+\frac{1}{\varphi^2}(\Delta_{N}-\nabla_{N}\phi\cdot\nabla_{N}).
\end{equation}
and using $(n-1)\varphi'/\varphi-\phi'=-\sqrt{(m-1)K}$,
we obtain \eqref{wp}.
\end{proof}

\begin{corollary}
Let $(N^n,g)$ be a complete Riemannian manifold with $Ric\geq-(n-1).$ If there exists a positive harmonic function $f$ on $N$ such that $|\nabla\log f|\equiv n-1$ on $N$, then $(N^n,g)$ is isometric to $(\mathbb{R}\times\Sigma^{n-1},dt^2+e^{-2t}g_{\Sigma}),$ where $(\Sigma^{n-1},g_{\Sigma})$ is complete and has nonnegative Ricci curvature. Moreover, $\log f=(n-1)t+\mathrm{constant}$.
\end{corollary}

We prove the Martin-boundary formula for the entropy of the
$L$-diffusion on a regular cover as in Section~2. The unweighted formula
appears in \cite[Section~3]{Wa08}.

Let $\Gamma=G$ be the group of deck transformations.
A positive $L$-harmonic function $h$ is minimal if every positive $L$-harmonic
function dominated by $h$ is proportional to it. Fix $o\in\widetilde M$.
The minimal Martin boundary $\partial^*\widetilde M$ consists of the minimal
positive $L$-harmonic functions $\xi$ normalized by $\xi(o)=1$. By the
Martin representation \cite{Anc90,Pinsky95}, the constant function $1$
has a unique representing probability measure $\nu$ satisfying
$$1=\int_{\partial^*\widetilde M}\xi(x)\,d\nu(\xi).$$
In the recurrent case, every positive harmonic function is constant
by stopping on balls, and $\nu$ is the unit mass at $\xi\equiv 1$.
The heat-kernel entropy $h=h(1)$ in \eqref{EqProfile} satisfies
\begin{equation}\label{MartinEntropy}
h=\int_{\widetilde M_0}\int_{\partial^* \widetilde{M}}\xi(x)
|\nabla\log \xi(x)|^2\,d\nu(\xi)\,d\mu(x).
\end{equation}
The inner integral is invariant under the deck group. In fact, for the action
$(\gamma\cdot\xi)(x)=\xi(\gamma^{-1}x)/\xi(\gamma^{-1}o)$, $\gamma\in \Gamma$, uniqueness of the representing measure gives
\begin{eqnarray}
d(\gamma_*\nu)(\xi)=\xi(\gamma o)\,d\nu(\xi). \label{invariance}
\end{eqnarray}
%which yields the invariance by change of variables.

The following Martin boundary representation formula of the entropy is an extension of the result due to Kaimanovich \cite{Kai86}. See also Wang \cite{Wa08}. 

\begin{theorem}\label{Th-Martin}
\[
h = \int_M \left( \int_{\partial^* \widetilde{M}} \xi(x) |\nabla \log \xi(x)|^2 d\nu(\xi) \right) d\mu(x).
\]
\end{theorem}

To prove the theorem, we need the following 

\begin{proposition}Let
 \[\Phi(x, y)=-\int_{\partial^*\widetilde{M}} \xi(y)\log {\xi(x)\over \xi(y)}d\nu(\xi),\] 
Then  $\Phi(x, x)=0$, 
$$\Phi(\gamma x, \gamma y)=\Phi(x, y)$$ for any $\gamma\in \Gamma$, 
and 
\begin{equation}
L_y \Phi(x, y)= \int_{\partial^*\widetilde{M}} \xi(y) |\nabla \log \xi(y)|^2d\nu(\xi). \label{Lyphi}
\end{equation}
\end{proposition}
\begin{proof} Obviously, $\Phi(x, x)=0$, and by \eqref{invariance}, we obtain
$$\Phi(\gamma x, \gamma y)=\Phi(x, y)$$ for any $\gamma\in \Gamma$. Acting $L_y$ on $\Phi(x, y)$ and exchanging the order of integration and 
$L_y$, the chain rule yields
\begin{align*}
L_y\Phi(x,y)
&=-\int_{\partial^*\widetilde M}\Bigl[
L_y\xi(y)\log\frac{\xi(x)}{\xi(y)}
+2\nabla_y\xi(y)\cdot\nabla_y\log\frac{\xi(x)}{\xi(y)}\\
&\qquad\qquad\qquad\quad
+\xi(y)L_y\log\frac{\xi(x)}{\xi(y)}\Bigr]\,d\nu(\xi)\\
&=-\int_{\partial^*\widetilde M}\Bigl[
L_y\xi(y)\log\frac{\xi(x)}{\xi(y)}
-2\nabla_y\xi(y)\cdot\nabla_y\log\xi(y)\\
&\qquad\qquad\qquad\quad
-\xi(y)L_y\log\xi(y)\Bigr]\,d\nu(\xi)\\
&=-\int_{\partial^*\widetilde M}\Bigl[
L_y\xi(y)\log\frac{\xi(x)}{\xi(y)}
-2|\nabla_y\log\xi(y)|^2\xi(y)\\
&\qquad\qquad\qquad\quad
-\xi(y)\left(\frac{L_y\xi(y)}{\xi(y)}
-|\nabla_y\log\xi(y)|^2\right)\Bigr]\,d\nu(\xi)\\
&=-\int_{\partial^*\widetilde M}\Bigl[
L_y\xi(y)\log\frac{\xi(x)}{\xi(y)}
-|\nabla_y\log\xi(y)|^2\xi(y)-L_y\xi(y)\Bigr]\,d\nu(\xi).
\end{align*}
Note that $L_y\xi(y)=0$. Therefore 
\begin{eqnarray*}
L_y \Phi(x, y)=\int_{\partial^*\widetilde{M}} |\nabla_y \log \xi(y)|^2\xi(y)d\nu(\xi).
\end{eqnarray*}
\end{proof}

\begin{proposition} 
Let $\widetilde{P}_{t}(x, y)$ be the heat kernel on $\widetilde M$ with respect to $d\mu$. For any $\gamma\in \Gamma$, we have 
$$\widetilde{P}_{t}(\gamma x, \gamma y)=\widetilde{P}_{t}(x, y).$$
Define
\[
u(\tau, x) = \frac{1}{\tau} \int_{\widetilde{M}} \Phi(x, y) \widetilde{P}_{\tau}(x, y) d\mu(y).
\]
Then 
It is easy to see that \(u\) descends to \(M\). 
\end{proposition}

\begin{proof}
Indeed,
\begin{align*}
u(\tau, \gamma x) &= \frac{1}{\tau} \int_{\widetilde{M}} \Phi(\gamma x, y) \widetilde{P}_{\tau}(\gamma x, y) d\mu(y) \\
&= \frac{1}{\tau} \int_{\widetilde{M}} \Phi(x, \gamma^{-1} y) \widetilde{P}_{\tau}(\gamma x, y) d\mu(y) \\
&= \frac{1}{\tau} \int_{\widetilde{M}} \Phi(x, z) \widetilde{P}_{\tau}(\gamma x, \gamma z) d\mu(z) \\
&= \frac{1}{\tau} \int_{\widetilde{M}} \Phi(x, z) \widetilde{P}_{\tau}(x, z) d\mu(z) \\
&= u(\tau,  x).
\end{align*}

\end{proof}

\begin{definition} \textit{The quantity}
\[
h(\widetilde{M}) = \int_M u(\tau, x)d\mu(x)
\]
\textit{is called the Kaimanovich-Vershik entropy.}

\end{definition}

\begin{proof}[{\bf Proof of Theorem \ref{Th-Martin}}] 
The proof is similar to  \cite{Wa08}. Using \eqref{Lyphi}, we have
\begin{align*}
u(\tau, x) &= \frac{1}{\tau} \int_{\widetilde{M}} \Phi(x, y) \widetilde{P}_{\tau}(x, y) d\mu(y) \\
&= \frac{1}{\tau} \int_{\widetilde{M}} \Phi(x, y) \left( \int_0^\tau \frac{\partial}{\partial t} \widetilde{P}_{t}(x, y) dt \right) d\mu(y) \\
&= \frac{1}{\tau} \int_0^\tau \left( \int_{\widetilde{M}} \Phi(x, y) L_y \widetilde{P}_{t}(x, y) d\mu(y) \right) dt \\
&= \frac{1}{\tau} \int_0^\tau \left( \int_{\widetilde{M}} L_y \Phi(x, y) \widetilde{P}_{t}(x, y) d\mu(y) \right) dt \\
&= \int_{\partial^* \widetilde{M}} \left[ \frac{1}{\tau} \int_0^\tau \left( \int_{\widetilde{M}} \xi(y) |\nabla \log \xi(y)|^2 \widetilde{P}_{t}(x, y) d\mu(y) \right) dt \right] d\nu(\xi) \\
&= \int_{\widetilde{M} \times \partial^* \widetilde{M} \times [0, 1]} \xi(y) |\nabla \log \xi(y)|^2 \widetilde{P}_{\tau s}(x, y) d\mu(y) d\nu(\xi) ds
\end{align*}
i.e.,
\begin{equation}
u(\tau, x) = \int_{\widetilde{M} \times \partial^* \widetilde{M} \times [0, 1]} \xi(y) |\nabla \log \xi(y)|^2 \widetilde{P}_{\tau s}(x, y) d\mu(y) d\nu(\xi) ds. \label{Wang3.1}
\end{equation}

Moreover
\begin{align*}
\frac{\partial u}{\partial \tau}(\tau, x) &= \int_{\widetilde{M} \times \partial^* \widetilde{M} \times [0, 1]} \xi(y) |\nabla \log \xi(y)|^2 s \left.\partial_t\widetilde{P}_t(x,y)\right|_{t=\tau s} d\mu(y) d\nu(\xi) ds \\
&= \int_{\widetilde{M} \times \partial^* \widetilde{M} \times [0, 1]} \xi(y) |\nabla \log \xi(y)|^2 s L_x \widetilde{P}_{\tau s}(x, y) d\mu(y) d\nu(\xi) ds \\
&= L \left( \int_{\widetilde{M} \times \partial^* \widetilde{M} \times [0, 1]} \xi(y) |\nabla \log \xi(y)|^2 s \widetilde{P}_{\tau s}(x, y) d\mu(y) d\nu(\xi) ds \right).
\end{align*}
As a result \(\int_M u(\tau, x) d\mu(x)\) is independent of \(\tau\), where \(d\mu\) is  the normalized weighted volume form.

By \eqref{Wang3.1} it is clear that
\[
u(\tau, x) \to \int_{\partial^* \widetilde{M}} \xi(x) |\nabla \log \xi(x)|^2 d\nu(\xi)
\]
as \(\tau \to 0\). Hence we derive the Martin boundary representation formula for \(h\).

\end{proof}

\begin{proof}[\bf{Proof of Theorem \ref{JLW3}}]
By the gradient estimate in \cite{Li05}, every positive $L$-harmonic function $\xi$
satisfies $|\nabla\log\xi(x)|\leq\sqrt{(m-1)K}$. Thus \eqref{MartinEntropy} and
the representation of the constant function give
\begin{eqnarray*}
h&=&\int_{\widetilde M_0}\int_{\partial^* \widetilde{M}}\xi(x)|\nabla\log \xi(x)|^2\,d\nu(\xi)\,d\mu(x)\\
&\leq& (m-1)K.
\end{eqnarray*}
In particular, for $K={(n-1)^2\over m-1}$, we get $h\leq(n-1)^2$.
If equality holds, then by deck invariance the nonnegative gradient deficit
has integral zero over each translate of $\widetilde M_0$. Since $\xi>0$,
Fubini's theorem and continuity give $|\nabla\log\xi|\equiv n-1$ on
$\widetilde M$ for $\nu$-almost every $\xi$. Applying Theorem~\ref{JLW2}
to one such $\xi$ gives the asserted splitting.
\end{proof}

\section{Probabilistic application}

The decomposition \eqref{wp} yields a skew-product representation of the
$L$-diffusion on $\mathbb R\times N$ in the setting of Theorem~\ref{JLW2}.

\begin{theorem}
Let $r_t$ be the one-dimensional diffusion process on $\mathbb R$ with generator
\[
\partial_r^2-\sqrt{(m-1)K}\,\partial_r,
\]
and let $\theta_t$ be a diffusion process on $N$ with generator
$\Delta_N-\nabla_N\phi\cdot\nabla_N$, independent of $r_t$.
Set
\[
A_t=\int_0^t\exp\left(2\sqrt{\frac{K}{m-1}}\,r_s\right)\,ds.
\]
Then the process $\bigl(r_t, \theta_{A_t}\bigr)$ has generator $L$, i.e., 
$$X_t=(r_t, \theta_{A_t}).$$
\end{theorem}

\begin{proof} By \eqref{wp}, we have the decomposition formula of the Witten Laplacian 
\begin{align*}
L=\frac{\partial^2}{\partial t^2}-\sqrt{(m-1)K}\frac{\partial}{\partial t}
+\exp\left(2\sqrt{\frac{K}{m-1}}t\right)\left(\Delta_{N}-\nabla_{N}\phi\cdot\nabla_{N}\right),
\end{align*}
where $\Delta_N$ denotes the Laplacian on $N$.

By It\^o's theory, there is an  one-to-one correspondence between the infinitesimal generator $L$ and the $L$-diffusion processes. 
Since the time change multiplies the second generator by the coefficient
in \eqref{wp}, we have the skew-product representation 
$$X_t=(r_t, \theta_{A_t}).$$

See \cite{FO89} for the general skew-product construction.

\end{proof}

\medskip

\begin{flushleft}

Si-Qi Jian\\

\medskip

{\sc School of Statistics and Data Science, Capital University of Economics and Business, Beijing 100070, China}\\
E-mail:  jiansiqi@cueb.edu.cn

\medskip

Xiang-Dong Li\\

\medskip
{\sc State Key Laboratory of Mathematical Sciences, Academy of Mathematics and Systems Science, Chinese Academy of Sciences, No. 55, Zhongguancun East Road, Beijing, 100190, China,  

and 

 School of Mathematics, University of Chinese Academy of Sciences, Beijing, 100049, China}
\\ Email: xdli@amt.ac.cn
\medskip

Yu-Zhao Wang

{\sc School of  Mathematics and Statistics, Shanxi University, Taiyuan, 030006, Shanxi, China}
\\ E-mail: {wangyuzhao@sxu.edu.cn}
\end{flushleft}


\begin{thebibliography}{99}
\bibitem{Anc90} Ancona, A. {Th$\acute{\rm{e}}$orie du potentiel sur les graphes et les vari$\acute{\rm{e}}$t$\acute{\rm{e}}$s. (French) [Potential theory on graphs and manifolds]} $\acute{\rm{E}}$cole d'$\acute{\rm{e}}$t$\acute{\rm{e}}$ de Probabilit$\acute{\rm{e}}$s de Saint-Flour XVIII-1988, 1-112, Lecture Notes in Math., 1427, Springer, Berlin, 1990.

\bibitem{AV72}
Avez, A.: {Entropie des groupes de type fini.} C. R. Acad. Sc. Paris.
 275A(1972), 1363-1366. MR0324741

\bibitem{AV74} Avez, A. Th\'eor\`eme de Choquet--Deny pour les groupes \`a
croissance non exponentielle. C. R. Acad. Sci. Paris S\'er. A 279 (1974), 25--28. MR0353405

\bibitem{BQ} D. Bakry, Z.-M. Qian,  Volume comparison theorems without 
Jacobi fields, Current trends in potential theory,
Theta Ser. Adv. Math., 4, Theta, Bucharest, 2005, pp. 115--122.

\bibitem{BS} A. Besse, {\it Einstein Manifolds}, Springer-Verlag, Berlin, 1987.

\bibitem{CC} J.Cheeger; T.Colding. {Lower bounds on Ricci curvature and the almost rigidity of warped products.} Ann. of Math. 144 (1996), 189-237.

\bibitem{CLN}
B. Chow, P. Lu, L. Ni. \emph{Hamilton's Ricci flow}. Science press, 2006.

  \bibitem{Dav89} Davies, E. B.\emph{Heat kernels and spectral theory.} Cambridge Tracts in Mathematics, 92. Cambridge University Press, 1989.

\bibitem{Der} Derriennic, Y. (1980). Quelques applications du th\'eor\`eme ergodique sous-additif. 
In Conference
on Random Walks (Kleebach, 1979) (French). Ast\'erisque 74, 183--201, 4. Soc.
Math. France, Paris. MR0588163

\bibitem{Er11} Erschler, A. (2011): Poisson-Furstenberg boundary of random walks on wreath products and free
metabelian groups. Comment. Math. Helv. 86, 113-143 Zbl 1254.20037 MR 2745278

\bibitem{FO89} M. Fukushima, Y. Oshima, On the skew product of
symmetric diffusion processes, Forum Math. 1 (1989), 103--142.
\bibitem{Gri99} Grigor'yan, A.: {Analytic and geometric background of recurrence and non-explosion of the Brownian motion on Riemannian
manifolds.} Bull. Amer. Math. Soc. 36  no. 2 (1999), 135-249.

 \bibitem{Gri09} Grigor'yan, A.  \emph{Heat kernel and analysis on manifolds.} AMS and International Press, 2009.

  \bibitem{Gu80} Guivarc'h, Y. {Th$\acute{\rm{e}}$or$\grave{\rm{e}}$mes quotients pour les marches al$\acute{\rm{e}}$atoires.} (French) Conference on Random Walks (Kleebach, 1979) (French), pp. 15-28, 3, Ast$\acute{\rm{e}}$risque, 74(1980), Soc. Math. France, Paris.

\bibitem{IK82} N. Ikeda, S. Watanabe, \emph{Stochastic Differential Equations
and Diffusion Processes}, North-Holland, Amsterdam, and Kodansha, Tokyo, 1981.

\bibitem{KV83}
Kaimanovich, V. A.,  Vershik, A. M.: {Random walk on discrete groups:
boundary and entropy. Ann. Probab.} 11(3) (1983), 457-490.

\bibitem{Kai86} Kaimanovich, V. A.:  {Brownian motion and harmonic functions on covering manifolds. An entropy approach.}
(Russian) Dokl. Akad. Nauk SSSR 288, no. 5 (1986) 1045-1049.
English translation: Soviet Math. Dokl. 33, No. 3 (1986) 812-816.

\bibitem{Kai98}
Kaimanovich, V. A.:{Hausdorff dimension of the harmonic measure on trees.}  Ergodic Theory Dynam. Systems 18  no. 3(1998), 631-660.

\bibitem{KL07} A. Karlsson, F. Ledrappier, Propri\'et\'e de
Liouville et vitesse de fuite du mouvement brownien. C. R. Math.
Acad. Sci. Paris 344 (2007), no. 11, 685--690.

\bibitem{Le83}
Ledrappier, F.: Une relation entre entropie, dimension et exposant pour certaines marches al\'eatoires. C. R. Acad. Sci. Paris S\'er. I Math. 296 (1983), no. 8, 369--372.

\bibitem{Le90}
Ledrappier, F.: {Harmonic measures and Bowen-Margulis measures.} Israel J. Math. 71  no. 3(1990), 275-287.


\bibitem{Led96} Ledrappier, F.: {Profil d'entropie dans le
cas continu, hommage $\acute{\textrm{a}}$ P.A. Meyer et J. Neveu.}
Ast$\acute{\textrm{e}}$risque 236(1996), 189-198.

\bibitem{Led10} Ledrappier, F.: {Linear drift and entropy for regular covers.}
Geom. Funct. Anal. 20, no. 3(2010), 710-725.

\bibitem{LS14} Ledrappier, F. Shu, L.: {Entropy rigidity of symmetric spaces without focal points.}
Trans. Amer.Math. Soc. 366(2014), 3805-3820.

\bibitem{LW10} Ledrappier, F. Wang, X. D.: {An integral formula
for the volume entropy with applications to rigidity.} J. Diff.
Geom. 85 (2010), no. 3, 461-477.



\bibitem{Li05}X.-D. Li, Liouville theorems for symmetric diffusion
operators on complete Riemannian manifolds, J. Math. Pures Appl. 84 (2005), 1295-1361.

\bibitem{Li11a}X.-D. Li, Perelman's entropy formula for the Witten Laplacian
on Riemannian manifolds via Bakry-\'Emery Ricci
curvature, Math. Ann. 353 (2012), 403-437.

\bibitem{LL13} S. Li, X.-D. Li, The W-entropy formula for the Witten Laplacian on
manifolds with time dependent metrics and potentials, Pacific J. Math. 278 (2015),
173--199.
\bibitem{LW} P. Li, J.-P. Wang, Complete manifolds with positive spectrum, II J. Differential Geometry. 62 (2002) 143-162.

\bibitem{Liu} G. Liu, A short proof of the rigidity of volume entropy,   Math. Res. Lett. 18 (2011), no. 01, 
151-153.

\bibitem{LP21} R. Lyons, Y. Peres, Poisson boundaries of lamplighter groups:
proof of the Kaimanovich--Vershik conjecture, J. Eur. Math. Soc. 23 (2021), 1133--1160.

 \bibitem{Ma74} P. Malliavin, {Asymptotic of Green's function of a Riemannian manifold and Ito's stochastic integral.} Proc. Nat. Acad. Sci. USA  71(1974)(2),
     381-383.
\bibitem{Math15} P. Mathieu, Differentiating the entropy of random walks  
on hyperbolic groups, Ann. of Probab. 2015, Vol. 43, No. 1, 166-187. DOI: 10.1214/13-AOP901
  \bibitem{Mu}
 O. Munteanu, On a characterization of the complex hyperbolic space. J. Differential Geom. 84 (2010), no. 3, 611-621.

   \bibitem{St}
 K. Sturm, Heat kernel bounds on manifolds. Math. Ann. 292 (1992), no. 1, 149-162.

   \bibitem{St2}
 K. Sturm,  Analysis on local Dirichlet spaces. I. Recurrence, conservativeness and $L^p$-Liouville properties.  J. Reine Angew. Math. 456 (1994), 173-196.

  \bibitem{SZ12}
 Y.H. Su, H.C. Zhang,   Rigidity of manifolds with Bakry-\'Emery Ricci curvature
bounded below, Geom Dedicata (2012) 160:321-331.

\bibitem{Ver99}A. M. Vershik, {Numerical characteristics of groups and corresponding relations}
Zapiski Nauchn. Semin. POMI 256, 5-18 (1999). English translation:
J. Math. Sci. 107, No. 5, 4147-4156 (2001).

\bibitem{Ver00} A. M.Vershik, {Dynamic theory of growth in groups: entropy, boundaries,
examples.} Uspekhi Mat. Nauk 55, No.4(334), 59-128 (2000). English
translation: Russian Math. Surveys 55, No.4, 667-733.

\bibitem{WLF} L.-F.Wang. The upper bound of the $L_{\mu}^2$ spectrum. Ann. Glob. Anal. Geom. 37(2010), 393-402.

\bibitem{Wa08} X.D.Wang.  {Harmonic functions, entropy, and a characterization of the hyperbolic space} J. Geom. Anal. 18 (2008), 272-284.

\bibitem{Woess} Woess,W.: Random walks on Infinite Graphs and Groups. Cambridge university
press (2000)

\bibitem{Pinsky95} R. G. Pinsky, \emph{Positive Harmonic Functions and Diffusion},
Cambridge Studies in Advanced Mathematics, vol.~45, Cambridge University Press,
Cambridge, 1995.

\end{thebibliography}
\end{document}